%% file: Kurose-Matsuzoe.tex
\documentclass{svmult}

\usepackage{type1cm}        
\usepackage{makeidx}         
\usepackage{graphicx}        
\usepackage{multicol}        
\usepackage[bottom]{footmisc}

\usepackage{newtxtext}       %
\usepackage{newtxmath}       

\def\R{\mathbb{R}} 
\def\M{\mathcal{M}} 
\def\N{\mathcal{N}} 
\def\S{\mathcal{S}} 

\makeindex             

\input{Kurose-MatsuzoeDef}

\begin{document}


\title*{Affine Differential Geometry and Statistical Structures}
\author{Takashi Kurose and Hiroshi Matsuzoe}
\institute{Takashi Kurose \at Department of Mathematical Sciences, Kwansei Gakuin University, Sanda, 669-1337 Japan. \email{crg31562@kwansei.ac.jp}
\and Hiroshi Matsuzoe \at Department of Computer Science, Nagoya Institute of Technology, Nagoya, 466-8555 Japan. \email{matsuzoe@nitech.ac.jp}}
%
%
\maketitle

\abstract*{Each chapter should be preceded by an abstract (no more than 200 words) that summarizes the content. The abstract will appear \textit{online} at \url{www.SpringerLink.com} and be available with unrestricted access. This allows unregistered users to read the abstract as a teaser for the complete chapter.
Please use the 'starred' version of the \texttt{abstract} command for typesetting the text of the online abstracts (cf. source file of this chapter template \texttt{abstract}) and include them with the source files of your manuscript. Use the plain \texttt{abstract} command if the abstract is also to appear in the printed version of the book.}

\abstract{After a brief introduction of the theory of affine immersions, the relationship between deformations of statistical manifolds and the realizability of statistical manifolds by affine immersions are introduced,  and as an application the definition and several properties of geometric divergences are reviewed. An outline of the geometry of affine distributions, a generalization of the theory of affine immersions, with related topic is also presented.}

\section{Introduction}
\label{sec:1}

\input{Kurose-Matsuzoe1.tex}

%
%
%

\section{Immersions to Affine Spaces}
\label{sec:2}

\input{Kurose-Matsuzoe2.tex}

\section{Realization of Statistical Structures via Affine Immersions}
\label{sec:3}

\input{Kurose-Matsuzoe3.tex}

\section{Geometric Divergences}
\label{sec:4}

\input{Kurose-Matsuzoe4.tex}

%
%

\section{Affine Distributions and Geometric Predivergences}
\label{sec:5}

\input{Kurose-Matsuzoe5.tex}

%
%
%

%

\bigskip



\end{document}

%% file: Kurose-MatsuzoeDef.tex
\newcommand{\calA}{\mathcal{A}}
\newcommand{\Xtilde}{\widetilde{X}}
\newcommand{\Ytilde}{\widetilde{Y}}

\newcommand{\CM}{\nu}	
\newcommand{\CPW}{W^{\mathrm{CP}}}	
\newcommand{\dualsp}[1]{\R_{#1}}	
\newcommand{\Herm}[1]{\mathrm{Herm}(#1)}	
\newcommand{\Image}{\mathop{\mathrm{Image}}}
\newcommand{\Ker}{\mathop{\mathrm{Ker}}}
\newcommand{\OCW}{W^{(1)}}	
\newcommand{\grad}{\mathop{\mathrm{grad}}\nolimits}
\newcommand{\pairing}[2]{\langle{#1},{#2}\rangle}
\newcommand{\Ric}{\mathrm{Ric}}
\newcommand{\RicOp}{\Ric^{\sharp}}
\newcommand{\SC}{\sigma}	
\newcommand{\trace}{\mathop{\mathrm{trace}}\nolimits}

\newcommand{\FCT}{\mathfrak{F}(\M)}
\newcommand{\VF}{\mathfrak{X}(\M)}

\newcommand{\nablastar}{\nabla^*}
\newcommand{\gammastar}{\gamma^*}
\newcommand{\psistar}{\psi^*}

\newcommand{\wtilde}{\widetilde}
\newcommand{\gtilde}{\tilde{g}}
\newcommand{\nablatilde}{\widetilde\nabla}
\newcommand{\nablatildestar}{(\widetilde\nabla)^*}
\newcommand{\Stilde}{\tilde{S}}
\newcommand{\tautilde}{\tilde{\tau}}
\newcommand{\xitilde}{\tilde{\xi}}
\newcommand{\rhotilde}{\tilde{\rho}}
\newcommand{\omegatilde}{\tilde{\omega}}
\newcommand{\deltatilde}{\tilde{\delta}}

\newcommand{\fdual}{\bar{f}}
\newcommand{\xidual}{\bar{\xi}}
\newcommand{\udual}{\bar{u}}

\newcommand{\fhat}{\hat{f}}
\newcommand{\xihat}{\hat{\xi}}

\newcommand{\omegaS}{\omega^S}
\newcommand{\gS}{g^S}
\newcommand{\nablaS}{\nabla^S}
\newcommand{\deltaS}{\delta^S}
\newcommand{\omegaR}{\omega^R}
\newcommand{\gR}{g^R}
\newcommand{\nablaR}{\nabla^R}
\newcommand{\deltaR}{\delta^R}

%% file: Kurose-Matsuzoe1.tex

The main aim of this chapter is to give an overview of the theory of affine immersions 
and its application to geometry of statistical structures, 
especially to the construction of divergence functions on statistical manifolds.

First, we outline foundations of affine immersions (of codimension one) and of centroaffine immersions of codimension two in Section \ref{sec:2}.
In Section \ref{sec:3}, conditions on statistical structures to be able to be induced by suitable equiaffine immersions or by suitable centroaffine immersions of codimension two are surveyed.
For detail about affine immersions, refer to Nomizu and Sasaki's book \cite{NSa1994}.

Applying the results described so far, geometric divergences and their properties are presented in Section \ref{sec:4}.

Finally, in Section \ref{sec:5} we present an outline of the theory of affine distributions, statistical manifolds admitting torsion and predivergences, which generalizes most of the results mentioned in the previous sections.

%% file: Kurose-Matsuzoe2.tex

We denote by $\R^N$ an $N$-dimensional affine space equipped with the standard flat affine connection $D$.
We fix global affine coordinates $x = (x^\alpha) = {}^t(x^1, \dots, x^N)$ on $\R^N$ and put $e_\alpha = \partial/\partial x^\alpha$, $\alpha = 1, \dots, N$, then $D_{e_\alpha}e_\beta = 0$, $\alpha, \beta = 1, \dots, N$, 
holds.

Let $\M$ be a connected orientable manifold of dimension $n \geq 2$.
Through this chapter we mainly deal with a local theory, hence we may assume that $\M$ is a domain in $\R^n$ covered by global coordinates $u = (u^i) = (u^1, \dots, u^n)$.
We write $\partial_i = \partial / \partial u^i$, $i = 1, \dots, n$.

Suppose that a (smooth) map $f : \M \to \R^N$ is given.
Then, $f$ is identified with an $\R^N$-valued function on $\M$, hence its differential map $f_* : T_p\M \to T_{f(p)}\R^N \cong \R^{N + 1}$, $p \in \M$ is given by
\[ f_*X = Xf = \sum_{i = 1}^n X^i\frac{\partial f}{\partial u^i}(p) \]
for $X = \sum_{i = 1}^n X^i(\partial_i)_p \in T_p\M$.
A vector field along $f$ is a map $\eta : \M \to T\R^N$ such that $\eta(p) \in T_{f(p)}\R^N$, $p \in \M$, and can be regarded as an $\R^N$-valued function on $\M$.
Its covariant derivative
$D_X\eta$ in the direction $X = \sum_{i = 1}^n X^i\partial_i$ is given by
\[ D_X\eta = \sum_{i = 1}^n X^i\frac{\partial\eta}{\partial u^i}(p). \]


\subsection{Affine Immersions of Codimension One}
\label{subsec:2.2}

Suppose that $f$ is an immersion from $\M$ to $\R^{n + 1}$.
Then at each point $p$ of $\M$, $f_*T_p\M$ is a codimension-one subspace of $T_{f(p)}\R^{n + 1} \cong \R^{n + 1}$, and we can take a \textit{transversal vector field} $\xi$ along $f$, that is, a map from $\M$ to $T\R^{n + 1}$ satisfying $\xi(p) \in T_{f(p)}\R^{n + 1}$ and
\begin{equation} \label{Eq:Decomposition}
T_{f(p)}\R^{n + 1} = f_*T_p\M \oplus \R\cdot\xi(p).
\end{equation}
According to \eqref{Eq:Decomposition}, we have two decompositions:
\begin{align}
\label{Eq:Decomp1}
D_Xf_*(Y) & = f_*(\nabla_XY) + g(X, Y)\xi, \\
\label{Eq:Decomp2}
D_X\xi & = - f_*(S(X)) + \tau(X)\xi,
\end{align}
where $X$ and $Y$ are arbitrary vector fields on $\M$.
From these formulas, we obtain a torsion-free affine connection $\nabla$, a symmetric $(0, 2)$-tensor field $g$, a $(1, 1)$-tensor field $S$ and a one-form $\tau$ on $\M$, which are called, respectively, the \textit{induced connection}, the \textit{affine fundamental form}, the \textit{affine shape operator} and the \textit{transversal connection form} for the pair $(f, \xi)$.

Though there are various choices of a transversal vector field $\xi$, it is easily verified that whether the affine fundamental form $g$ is definite everywhere on $\M$ or not is independent of the choice
.
Hence we can say that the immersion $f$ (not the pair $(f, \xi)$) is (\textit{strictly}) \textit{convex} if $g$ is definite everywhere on $\M$.

From now on, we always assume that $f$ is strictly convex and $g$ is positive definite on $\M$, which can be achieved by taking $- \xi$ as a transversal vector field if necessary.
Under these assumptions, we can make $\tau$ identically zero by modifying $\xi$ suitably.
We call such $\xi$ with $\tau = 0$ an \textit{equiaffine} transversal vector field along $f$, and the pair $(f, \xi)$ an \textit{equiaffine immersion} in this article.

\begin{proposition}
When $\xi$ is equiaffine, another transversal vector field $\xitilde$ is equiaffine if and only if there exists a function $\phi$ on $\M$ such that
\begin{equation} \label{Eq:RelBetweenTwoEATVFs}
\tilde\xi = e^{- \phi}(f_*\grad_g\phi + \xi),
\end{equation}
where $\grad_g\phi$ is a vector field on $\M$ defined by $g(\,\cdot\,,\, \grad_g\phi) = d\phi$.

Moreover, when \eqref{Eq:RelBetweenTwoEATVFs} holds, 
the induced connection $\nablatilde$ and the affine fundamental form $\gtilde$ 
for the pair $(f, \xitilde)$ are given by
\begin{gather}
\label{Eq:nabldatilde}
\nablatilde_XY = \nabla_XY - g(X, Y)\grad_g\phi, \\
\label{Eq:gtilde}
\gtilde(X, Y) = e^{\phi}g(X, Y).
\end{gather}
\end{proposition}

Since $D$ is flat, we have both $D_XD_Yf_*(Z) - D_YD_Xf_*(Z) - D_{[X, Y]}f_*(Z) = 0$ and $D_XD_Y\xi - D_YD_X\xi - D_{[X, Y]}\xi = 0$.
Calculating the left-hand sides of these identities using the decompositions above, we obtain the following formulas:
\begin{gather}
\label{Eq:Gauss}
R(X, Y)Z = g(Y, Z)S(X) - g(X, Z)S(Y), \\
\label{Eq:Codazzi1}
(\nabla_Xg)(Y, Z) = (\nabla_Yg)(X, Z), \\
\label{Eq:Codazzi2}
(\nabla_XS)(Y) = (\nabla_YS)(X),
\end{gather}
where $R$ is the curvature tensor of $\nabla$, $(\nabla_Xg)(Y, Z) = Xg(Y, Z) - g(\nabla_XY, Z) - g(Y, \nabla_XZ)$ and $(\nabla_XS)(Y) = \nabla_X(S(Y)) - S(\nabla_XY)$.
Equation \eqref{Eq:Gauss} is called the \textit{Gauss equation} for $(f, \xi)$, and equations \eqref{Eq:Codazzi1} and \eqref{Eq:Codazzi2} are called the \textit{first} and the \textit{second Codazzi equations}, respectively.
It follows from the first Codazzi equation \eqref{Eq:Codazzi1}, $(\M, g, \nabla)$ is a statistical manifold,  thus we might study the geometry of $(\M, g, \nabla)$ using $(x, \xi)$.
However, not all statistical manifolds can be obtained in this way (see Section \ref{sec:3.2}).

\begin{example} \label{Ex:1}
Taking a smooth function $\psi$ on a domain $U$ of $\R^n$, we define an immersion $f$ of $\M = U$ to $\R^{n + 1}$ and a transversal vector field $\xi$ by
\begin{equation*}
f(u) = {}^t(u^1, \dots, u^n, \psi(u)), \quad \xi(u) = {}^t(0, \dots, 0, 1), \quad u = (u^1, \dots, u^n) \in \M.
\end{equation*}
For vector fields $X = \sum_{i = 1}^n X^i\partial_i$ and $Y = \sum_{i = 1}^n Y^i\partial_i$ on $\M$, direct calculation shows that
\begin{equation*}
\nabla_XY = \sum_{i, j = 1}^n X^j\frac{\partial Y^i}{\partial u^j}\partial_i \quad\text{and}\quad g(X, Y) = \sum_{i, j = 1}^n X^iY^j\frac{\partial^2\psi}{\partial u^i\partial u^j},
\end{equation*}
in particular, $\nabla_{\partial_i}{\partial_j} = 0$.
Consequently, $\nabla$ is a flat affine connection with affine coordinates $(u^1, \dots, u^n)$ and $g$ is a Hessian metric with a potential function $\psi$.
(For Hessian metrics, see Shima \cite{Shima2007}.)
\end{example}

\begin{example} \label{Ex:2}
Let $f$ be an immersion of $n$-dimensional manifold $\M$ to $\R^{n + 1}$, and $\xi$ a transversal vector field $\xi$ along $f$.
If they satisfy that there exists a real constant $K$ such that $Kf + \xi$ is constant on $\M$, then 
for any $X \in \VF$, we have $Kf_*X + D_X\xi = 0$, and hence $\xi$ is equiaffine and $S = KI$, where $I$ is the identity.
In particular, equation \eqref{Eq:Gauss} implies that $R(X, Y)Z = K(g(Y, Z)X - g(X, Z)Y)$ holds, or equivalently, $(\M, g, \nabla)$ is of constant curvature $K$.
As we see in Section \ref{sec:3.2}, any statistical manifold of constant curvature can be (locally) obtained in this way.
\end{example}

The following is a variant of what called the fundamental theorem of affine immersions:
\begin{theorem}
Let $(\M, g, \nabla)$ be a simply connected statistical manifold of dimension $n \geq 2$ with a $(1, 1)$-tensor field $S$ that satisfies the Gauss equation \eqref{Eq:Gauss} and the second Codazzi equation \eqref{Eq:Codazzi2}.
Then there exists an equiaffine immersion $(f, \xi)$ satisfying \eqref{Eq:Decomp1} and \eqref{Eq:Decomp2}.

Moreover, 
if both $(f, \xi)$ and $(\tilde f, \tilde\xi)$ are such equiaffine immersions, there exists a non-singular matrix $A$ of order $n + 1$ and a vector $b \in \R^{n + 1}$ such that
\[ \tilde f(p) = Af(p) + b \quad\text{and}\quad \xi(p) = A\xi(p), \quad p \in \M. \]
\end{theorem}

\subsection{Centroaffine Immersions of Codimension Two}

A \textit{centroaffine immersion of codimension two} is an immersion $f$ of an $n$-dimensional connected orientable manifold $\M$ to $\R^{n + 2}$ such that the position vector $f(p) \in \R^{n + 2}$ is, by identifying $\R^{n + 2}$ with the tangent space $T_{f(p)}\R^{n + 2}$, transversal to $f_*T_p\M$ at each point $p$ of $\M$.
In this case, we can choose a vector field $\xi$ of $\R^{n + 2}$ along $f$ such that 
\begin{equation} \label{Eq:CADecomp0}
T_{f(p)}\R^{n + 2} = \R\cdot f(p) \oplus f_*T_p\M \oplus \R\cdot\xi(p), \quad p \in \M
\end{equation}
holds.

Decomposing 
$D_X(f_*Y)$ and $D_X\xi$ for vector fields $X, Y$ on $\M$ according to \eqref{Eq:CADecomp0} we have
\begin{align}
\label{Eq:CADecomp1}
D_X(f_*Y) & = h(X, Y)f + f_*(\nabla_XY) + g(X, Y)\xi, \\
\label{Eq:CADecomp2}
D_X\xi & = \sigma(X)f - f_*(S(X)) + \tau(X)\xi,
\end{align}
where $h$ and $g$ is symmetric $(0, 2)$-tensor fields, $\nabla$ is a torsion-free affine connection, $\sigma$ and $\tau$ are one-forms, and $S$ a $(1, 1)$-tensor field on $\M$.


As is in the case of codimension one, by observing how these quantities depend on the choice of $\xi$, we can check that:
\begin{itemize}
\item whether $g$ is definite or not depends only on $f$;
\item when $g$ is definite, we can take $\xi$ as $g$ is positive definite and $\tau$ vanishes everywhere on $\M$.
\end{itemize}
Following the codimension one case, when $g$ is definite $f$ is said to be 
\textit{convex}, and when $\tau = 0$ on $\M$ the pair $(f, \xi)$ is called an \textit{equicentroaffine immersion of codimension two}.

\begin{remark}
When an equiaffine immersion $(\fhat, \xihat)$ (of codimension one) is given, we obtain an equicentroaffine immersion $(f, \xi)$ of codimension two by setting $f = \begin{pmatrix} \fhat \\ 1 \end{pmatrix}$ and $\xi = \begin{pmatrix} \xihat \\ 0 \end{pmatrix}$.
The quantities $g$, $\nabla$ and $S$ for $(f, \xi)$ coincide respectively with those of $(\fhat, \xihat)$, and both $h$ and $\sigma$ identically vanish.
\end{remark}

\begin{proposition} \label{Fact:CentroAffine}
Suppose that $(f, \xi)$ is a convex equicentroaffine immersion of codimension two.
Then the pair $(g, \nabla)$ induced on $\M$ by $(f, \xi)$ forms a statistical structure on $\M$ and the following formulas hold:
\begin{align}
& R(X, Y)Z = g(Y, Z)S(X) - g(X, Z)S(Y) - h(Y, Z)X + h(X, Z)Y, \label{Eq:CA-G} \\
& (\nabla_X h)(Y, Z) + g(Y, Z)\sigma(X) = (\nabla_Y h)(X, Z) + g(X, Z)\sigma(Y), \label{Eq:CA-CT} \\
& (\nabla_X S)(Y) + \sigma(X)Y = (\nabla_Y S)(X) + \sigma(Y)X, \label{Eq:CA-CS} \\
& h(X, S(Y)) - h(Y, S(X)) = (\nabla\sigma)(Y; X) - (\nabla\sigma)(X; Y), \label{Eq:CA-R1} \\
& g(X, S(Y)) = g(Y, S(X)). \label{Eq:CA-R2}
\end{align}
\end{proposition}

\begin{theorem}
Let $(\M, g, \nabla)$ be a simply connected statistical manifold of dimension $n \geq 2$ with a symmetric $(0, 2)$-tensor field $h$, a $(1, 1)$-tensor field $S$, and a $1$-form $\sigma$ that satisfy equations \eqref{Eq:CA-G}--\eqref{Eq:CA-R2}.
Then there exists an equicentroaffine immersion $(f, \xi)$  of codimension two satisfying \eqref{Eq:CADecomp1} and \eqref{Eq:CADecomp2}.

Moreover, 
if both $(f, \xi)$ and $(\tilde f, \tilde\xi)$ are such two equicentroaffine immersions, there exists a non-singular matrix $A$ of order $n + 2$ such that
\[ \tilde f(p) = Af(p) \quad\text{and}\quad \xi(p) = A\xi(p), \quad p \in \M. \]

\end{theorem}

%% file: Kurose-Matsuzoe3.tex

\subsection{Deformation of Statistical Structures}
\label{sec:3.1}

\subsubsection{$1$-Conformal Deformation}
\label{sec:3.1.1}


For a real number $\alpha$, two statistical structures $(g, \nabla)$ and $(\gtilde, \nablatilde)$ on $\M$ are said to be \textit{$\alpha$-conformally equivalent} if there exists a function $\phi$ on $\M$ such that
\begin{align}
\label{Eq:AlphaConfDeform1}
\gtilde(X, Y) & = e^\phi g(X, Y), \\
\label{Eq:AlphaConfDeform2}
\nablatilde_XY & = \nabla_XY - \frac{1 + \alpha}{2}g(X, Y)\grad_g\phi + \frac{1 - \alpha}{2}\left\{d\phi(X)Y + d\phi(Y)X\right\}.
\end{align}
It is easily verified that $\alpha$-conformal equivalence is an equivalence relation on the class of statistical structures.
Two statistical structures $(g, \nabla)$ and $(\gtilde, \nablatilde)$ are $\alpha$-conformally equivalent if and only if their dual statistical structures $(g, \nablastar)$ and $(\gtilde, \nablatildestar)$ are $(- \alpha)$-conformally equivalent.

A statistical structure $(g, \nabla)$, or a statistical manifold $(\M, g, \nabla)$, is said to be \mbox{($\nabla$-)$\alpha$-\textit{conformally flat}} if $(g, \nabla)$ is $\alpha$-conformally equivalent to a flat statistical structure in a neighborhood of an arbitrary point of $\M$.
It is easily verified that $(\M, g, \nabla)$ is $(- 1)$-conformally flat if and only if $\nabla$ is a projectively flat connection with symmetric Ricci tensor.
Hence the following proposition follows.

\begin{proposition}
A statistical manifold $(\M, g, \nabla)$ is $1$-conformally flat if and only if the dual connection $\nablastar$ is a projectively flat connection with symmetric Ricci tensor.
\end{proposition}

The geometric meaning of $\nabla$-$\alpha$-conformal flatness ($\alpha \neq \pm 1$) is not clear even if $\alpha = 0$.
The idea of $\alpha$-conformal change was originally formulated by Okamoto, Amari and Takeuchi \cite{OAT1991}, through the geometric consideration of sequential estimation theory in statistical inference.
In their study, however, it seems that $h$-$\alpha$-conformal flatness, that is, conformal flatness of $h$ in the usual sense is meaningful.

Let $\Ric$ be the Ricci tensor of $\nabla$.
The function $\SC = \trace_g\Ric$ is called the {\it scalar curvature} of $(\M, g, \nabla)$.
The \textit{Ricci operator} $\RicOp$ of $(\M, g, \nabla)$ is the $(1, 1)$-tensor field determined by
\begin{equation*}
g(\RicOp(X), Y) = \Ric(X, Y).
\end{equation*}
We define the {\it $1$-conformal curvature tensor} $\OCW$ as follows:
\begin{equation*}
\begin{aligned}
\OCW(X, Y)Z & = R(X, Y)Z - g(Y, Z)\left(\frac{\SC}{n - 1}X - \RicOp(X)\right) \\
& \qquad + g(X, Z)\left(\frac{\SC}{n - 1}Y - \RicOp(Y)\right).
\end{aligned}
\end{equation*}

\begin{proposition} \label{Prop:Invariance}
The $1$-conformal curvature tensor $\OCW$ is invariant under any $1$-conformal change.
\end{proposition}

\begin{theorem} \label{Th:1ConfCurv}
A statistical manifold $(\M, g, \nabla)$ of dimension $n \geq 3$ is $1$-conformally flat if and only if the $1$-conformal curvature tensor $\OCW$ vanishes everywhere on $\M$.
\end{theorem}

\begin{remark}
For a two-dimensional statistical manifold $(\M, g, \nabla)$, 
the tensor field $\OCW$ identically vanishes, and $(\M, g, \nabla)$ is $1$-conformally flat if and only if
\[ (X\sigma)Y - (\nabla_X\RicOp)(Y) = (Y\sigma)X - (\nabla_Y\RicOp)(X) \]
holds for any vector fields $X$, $Y$ on $\M$.
\end{remark}

\subsubsection{Conformal-Projective Deformation}
\label{sec:3.1.2}

Two statistical structures $(g, \nabla)$ and $(\gtilde, \nablatilde)$ on $\M$ are said to be \textit{con\-for\-mal\-ly-projectively equivalent}
if there exist two functions $\phi$ and $\psi$ on $\M$ satisfying that
\begin{align}
\gtilde(X, Y) & = e^{\phi + \psi} g(X, Y), \label{Eq:CP1} \\
\nablatilde_XY & = \nabla_XY + d\phi(Y)X + d\phi(X)Y - g(X, Y)\grad_g\psi, \label{Eq:CP2}
\end{align}
for arbitrary vector fields $X$ and $Y$.
We call the change $(g, \nabla) \to (\gtilde, \nablatilde)$ a \textit{conformal-projective change}.


The idea of conformal-projective equivalence of statistical manifolds was introduced by Matsuzoe \cite{Matsuzoe1998} to characterize the statistical structures induced by centroaffine immersions of codimension two.

A conformal-projective change is a composite of a projective change and a `dual change' of a projective change.
On the other hand, conformal-projective equivalence can be considered as a natural generalization of conformal equivalence of Riemannian metrics; in fact, for two Riemannian metrics, say $g$ with Levi-Civita connection $\nabla$ and $\gtilde$ with $\nablatilde$, we can easily see that $(g, \nabla) \to (\gtilde, \nablatilde)$ is a conformal-projective change if and only if $g \to \gtilde$ is a conformal change of Riemannian metrics.

A statistical structure $(g, \nabla)$, or a statistical manifold $(\M, g, \nabla)$, is said to be \textit{conformally-projectively flat} if for each point $p$ of $\M$, there exists a conformal-projective change of $(g, \nabla) \to (\gtilde, \nablatilde)$ such that $\nablatilde$ is flat in a neighborhood of $p$.
By the fact we remarked above, a Riemannian manifold $(\M, g)$ is conformally-projectively flat if and only if it is conformally flat.

Similar to the case of $1$-conformal deformation, we can define the `conformal-projective curvature tensor' $\CPW$ which is invariant under a conformal-projective change and characterizes the conformally-projectively flat statistical manifolds (of dimension greater than three).
For more detail about $\CPW$, see \cite{Kurose2002}.

%

%
%
%

\subsection{Statistical Manifolds Realized by Affine Immersions}
\label{sec:3.2}

When a statistical structure $(g, \nabla)$ is induced on a manifold $\M$ by an equiaffine immersion or an equicentroaffine immersion of codimension two, the statistical manifold $(\M, g, \nabla)$ is said to be \textit{realized} by the affine immersion.
In this section, we describe the relationship between the realizability of statistical manifolds by affine immersions and their flatness under $1$-conformal or conformal-projective deformation.

%

\begin{theorem}
Suppose that $(g, \nabla)$ be a statistical structure on a simply connected manifold $\M$ of dimension $n \geq 2$.
Then $(g, \nabla)$ is induced by some equiaffine immersion if and only if it is $1$-conformally flat.
\end{theorem}

When $\dim \M \geq 3$, It is easily shown that $(\M, g, \nabla)$ has constant curvature if both $\nabla$ and $\nablastar$ are $1$-conformally flat.
Therefore both a statistical manifold and its dual statistical manifold can be realized by equiaffine immersions if and only if the statistical manifold has constant curvature.

\begin{proposition}
A simply connected statistical manifold with constant curvature $K$ can be realized by an equiaffine immersion $(f, \xi)$ such that $\xi + Kf$ is constant on $\M$.
\end{proposition}

If we consider equicentroaffine immersions of codimension two, we can realize a wider class of statistical manifolds.
In fact, Matsuzoe \cite{Matsuzoe1998} showed the following:
\begin{theorem}
Suppose that $(g, \nabla)$ be a statistical structure on a simply connected manifold $\M$ of dimension $n \geq 2$.
Then $(g, \nabla)$ is induced by some equicentroaffine immersion of codimension two if and only if it is conformally-projectively flat.

\end{theorem}

%% file: Kurose-Matsuzoe4.tex
On a family of probability distributions, the Fisher information and the (e)- and (m)-connections are derived from the derivations of the Kullback-Leibler divergence.
Conversely, Nagaoka and Amari \cite{NA1982} defined on a dually flat space a two-point function called the \textit{canonical divergence} that  recovers the Kullback-Leibler divergence when the dually flat space comes from an exponential family.
Subsequently, Eguchi \cite{Eguchi1992} constructed the theory of contrast functions by generalizing the process deriving geometric structures from the Kullback-Leibler divergence.

In this section, after giving the outline of the theory of contrast functions, we describe a certain canonical method of constructing contrast functions for statistical manifolds which are realizable by affine immersions.

\subsection{Contrast Functions}
\label{sec:4.1}

On the product space $\M \times \M$, identifying its tangent space at $(p, q) \in \M \times \M$ with the direct sum $T_p\M \oplus T_q\M$, we can determine a vector field $(X, Y)$, where $X$ and $Y$ are vector field on $\M$, by $(X, Y)_{(p, q)} = (X_p, Y_q)$.
For a function $\rho$ on $\M \times \M$, we put
\begin{equation*}
\rho[X_1\dots X_i|Y_1\cdots Y_j](p) = \left.(X_1, 0)\cdots (X_i, 0)(0, Y_1)\dots (0, Y_j)\rho\right|_{(p, p)}, \quad p \in \M,
\end{equation*}
where $X_1, \dots, X_i, Y_1, \dots, Y_j$, $i, j \geq 0$ are arbitrary vector fields on $\M$.

\begin{proposition}
For vector fields $X_1, \dots, X_i, Y_1, \dots, Y_j, Z, W$
and a function $\phi$ on $\M$, we have
\begin{enumerate}
\item $\rho[X_1\dots X_i|Y_1\dots Y_j]$ is $\R$-linear in $X_1, \dots, X_i, Y_1, \dots, Y_j$;
\item $\rho[(\phi X_1)X_2\cdots X_i|Y_1\cdots Y_j] = \rho[X_1\cdots X_i|(\phi Y_1)Y_2\cdots Y_j] = \phi\rho[X_1\cdots X_i|Y_1\cdots Y_j]$;
\item $Z\rho[X_1\cdots X_i|Y_1\cdots Y_j] = \rho[ZX_1\cdots X_i|Y_1\cdots Y_j] + \rho[X_1\cdots X_i|ZY_1\cdots Y_j]$;
\item $\rho[[Z, W]X_1\cdots X_i|Y_1\cdots Y_j] = \rho[ZWX_1\cdots X_i|Y_1\cdots Y_j] - \rho[WZX_1\cdots X_i|Y_1\cdots Y_j]$.
\end{enumerate}
\end{proposition}

\begin{corollary}
\begin{enumerate}
\item If $\rho[\,|\,] = 0$, or equivalently, if $\rho$ vanishes on the diagonal set of $\M \times \M$, then $\rho[X|\,] = - \rho[\,|X]$ holds for any vector field on $\M$.
\item If $\rho[X|\,] = 0$ for any vector field $X$ on $\M$, then $\rho[XY|\,] = - \rho[X|Y]$ holds and we have a $(0, 2)$-symmetric tensor field $g$ on $\M$ by
\begin{equation} \label{Eq:gIndByContrastFct}
g(X, Y) = - \rho[X|Y].
\end{equation}
\end{enumerate}
\end{corollary}

\begin{definition}[Eguchi \cite{Eguchi1992}]
A function $\rho$ on $\M \times \M$ is called a \textit{contrast function} of $\M$ if the following three conditions are satisfied:
\begin{enumerate}
\item $\rho[\,|\,] = 0$;
\item $\rho[X|\,] = 0$ for an arbitrary vector field $X$ on $\M$;
\item The tensor field $g$ defined by \eqref{Eq:gIndByContrastFct} is positive definite.
\end{enumerate}
\end{definition}
When a contrast function is given, a statistical structure is induced on $\M$ by the following way:

\begin{proposition}[Eguchi \cite{Eguchi1992}]
Let $\rho$ be a contrast function on $\M$ and $g$ the Riemannian metric induced by \eqref{Eq:gIndByContrastFct}
Then, we have torsion-free affine connections $\nabla$ and $\nablastar$ on $\M$ by
\begin{equation*} \label{Eq:nablaIndByContrastFct}
g(Z, \nabla_XY) = - \rho[XY|Z] \quad\text{and}\quad g(\nablastar_XZ, Y) = - \rho[Y|XZ].
\end{equation*}
Moreover, $(g, \nabla)$ is a statistical structure on $\M$ and $\nablastar$ is the dual connection of $\nabla$ with respect to $g$.
\label{Prop:StatistStrIndByContrastFct}
\end{proposition} 
We call the statistical structure $(g, \nabla)$ given by Proposition $\ref{Prop:StatistStrIndByContrastFct}$ the \textit{induced statistical structure by $\rho$}.
Matumoto \cite{Matumoto1993} showed that any statistical structure can be  induced by a suitably constructed contrast function.


%
%
%

\subsection{The Geometric Divergences on Conformally-projectively Flat Statistical Manifolds}
\label{sec:4.3}

Let $(g, \nabla)$ be a conformally-projectively flat statistical structure on an $n$-dimensional simply connected manifold $\M$, and let $(f, \xi)$ be one of equicentroaffine immersions of codimension two of $\M$ which realizes $(g, \nabla)$.

Denoting by $\dualsp{n + 2} = (\R^{n + 2})^*$ the dual space of $\R^{n + 2}$ and by $\pairing{\udual}{u}$ the pairing of $\udual \in \dualsp{n + 2}$ and $u \in \R^{n + 2}$, we define maps $\fdual$ and $\xidual$ from $\M$ to $\dualsp{n + 2}$ in the following way: for any $p \in \M$ and $X \in T_p\M$, 
\begin{alignat*}{3}
\pairing{\fdual(p)}{f(p)} & = 0, & \quad \pairing{\fdual(p)}{f_*X} & = 0, & \quad \pairing{\fdual(p)}{\xi(p)} & = 1, \\
\pairing{\xidual(p)}{f(p)} & = 1, & \quad \pairing{\xidual(p)}{f_*X} & = 0, & \quad \pairing{\xidual(p)}{\xi(p)} & = 0.
\end{alignat*}
%
The
pair $(\fdual, \xidual)$ also forms an equicentroaffine immersion of codimension two (to $\dualsp{n + 2}$), and 
it 
induces the dual statistical structure $(g, \nablastar)$ on $\M$.
%
The immersion $(\fdual, \xidual)$ is called the \textit{dual immersion} of $(f, \xi)$.
Using these immersions of $\M$, we determine a function $\rho$ on $\M \times \M$ by
\begin{equation} \label{Eq:GeomDiv2}
\rho(p, q) = \pairing{\fdual(q)}{f(p)}, \quad p, q \in \M.
\end{equation}
Then, we obtain the following proposition:

\begin{proposition}[Matsuzoe \cite{Matsuzoe1999}]
The function $\rho$ 
is a contrast function on $\M$ which induces the statistical structure $(g, \nabla)$.
Moreover, it depends only on the statistical structure $(g, \nabla)$, not on a choice of an equicentroaffine immersion $(f, \xi)$.
\end{proposition}
Thus, for conformally-projectively flat statistical manifolds, we can determine `standard' contrast functions in a unique way.
%
\begin{definition}
The function $\rho$ on $\M \times \M$ defined by equation \eqref{Eq:GeomDiv2} is called the \textit{geometric divergence} of the statistical manifold $(\M, g, \nabla)$.
\end{definition}
One of the most typical examples of geometric divergence is the canonical divergences on dually flat spaces, which we mention in the next subsection.

\subsection{Geometric Divergences on $1$-Conformally Flat Statistical Manifolds}
\label{sec:4.2}



In this subsection, we suppose that $(g, \nabla)$ is a $1$-conformally flat statistical structure on $\M$.
Then, $(g, \nabla)$ can be induced by an equiaffine immersion $(f, \xi)$ on $\M$.
On the other hand, the result in the previous subsection implies that $(\M, g, \nabla)$ has the geometric divergence $\rho$ since $1$-conformal flatness implies conformal-projective flatness.

We first state that $\rho$ can be written by $(f, \xi)$ and terms derived from it.
We define the {\it conormal map} $\CM : \M \to \dualsp{n + 1}$ in the following way: for any $p \in \M$ and $X \in T_p\M$, 
\begin{align*}
\pairing{\CM(p)}{f_*X} = 0 \quad\text{and}\quad \pairing{\CM(p)}{\xi(p)} = 1.
\end{align*}
Then we have:
\begin{proposition}
Let $(\M, g, \nabla)$ be a $1$-conformally flat statistical manifold realized by an equiaffine immersion $(f, \xi)$, and let $\nu$ be the conormal map of $(f, \xi)$.
Then the geometric divergence $\rho$ of $(\M, g, \nabla)$ is given by
\begin{equation} \label{Eq:GeomDiv}
\rho(p, q) = \pairing{\CM(q)}{f(p) - f(q)}, \quad p, q \in \M.
\end{equation}
\end{proposition}
Note that the right-hand side of \eqref{Eq:GeomDiv} is, as a function in $q \in \M$, known as the affine support function for $(f, \xi)$ from $f(p)$.

\begin{example}
For the equiaffine immersion $(f, \xi)$ treated in Example \ref{Ex:1}, the conormal map is given by $\CM(u) = (- \partial_1\psi(u), \dots, - \partial_n\psi(u), 1)$, $u \in \M$.
Hence, the geometric divergence $\rho$ of the corresponding statistical structure $(g, \nabla)$ is 
\begin{align*}
\rho(u, v) & 
= - \sum_{i = 1}^n u^i\partial_i\psi(v) + \psi(u) + \psistar(v),
\end{align*}
where $\psistar(v) = \sum_{i = 1}^n v^i\partial_i\psi(v) - \psi(v)$ is the Legendre transform of $\psi(u)$.
Thus $\rho$ coincides with the canonical divergence of the dually flat space $(\M, g, \nabla, \nablastar)$ (cf.\ \cite[Section 3.4]{AN2000}).
\end{example}

\begin{remark}
Suppose that $\rho$ is a contrast function on $\M$ with $(g, \nabla)$ as the induced statistical structure.
For a given function $\phi$ on $\M$, a function $\wtilde\rho$ on $\M \times \M$ defined by
$\rhotilde(p, q) = e^{\phi(q)}\rho(p, q)$, $p, q \in \M$, is also a contrast function and induces the statistical structure $(\gtilde, \nablatilde)$ satisfying equations \eqref{Eq:AlphaConfDeform1} and \eqref{Eq:AlphaConfDeform2} with $\alpha = 1$.
Moreover, if $\rho$ is the geometric divergence of $(\M, g, \nabla)$, $\rhotilde$ is the geometric divergence of $(\M, \gtilde, \nablatilde)$.
\end{remark}

The following theorem is a generalization of the Pythagorean formula for  the canonical divergences of dually flat spaces (cf. \cite{AN2000} and \cite{Kurose1994}).

\begin{theorem} \label{Th:GeneralizedPythagoreanFormula}
Suppose that $(\M, g, \nabla)$ is a simply connected statistical manifold with constant curvature $K$.
For three points $p, q, r \in \M$, let $\gamma : [0, 1] \to \M$ be a $\nabla$-geodesic with $\gamma(0) = q$, $\gamma(1) = p$, and $\gamma^* : [0, 1] \to \M$ a $\nablastar$-geodesic with $\gamma^*(0) = q$, $\gamma^*(1) = r$.
If the velocity vectors $\dot\gamma(0)$ and $\dot{\gamma}^*(0)$ are mutually orthogonal with respect to $g$, then the divergence $\rho$ satisfies
\begin{equation} \label{Eq:GPF}
\rho(p, r) = \rho(p, q) + \rho(q, r) - K\rho(p, q)\rho(q, r).
\end{equation}
\end{theorem}

Note that formula \eqref{Eq:GPF} can be rewritten as
\begin{equation} \label{Eq:GPF1}
\left(1 - K\rho(p, r)\right) = \left(1 - K\rho(p, q)\right)\left(1 - K\rho(q, r)\right).
\end{equation}
When $(\M, g, \nabla)$ is either the standard sphere ($K = 1$), the Euclidean space ($K = 0$) or the hyperbolic space ($K = -1$), our result reduces to the well-known Py\-thag\-o\-re\-an theorem on each space:
If a geodesic triangle $\triangle pqr$ has a right angle at the vertex $q$,
\[ \begin{cases}
\cos |\overset\frown{pr}| = \cos |\overset\frown{pq}|\cdot\cos |\overset\frown{qr}| & \text{if $K = 1$,} \\
|\overline{pr}|^2 = |\overline{pq}|^2 + |\overline{qr}|^2 & \text{if $K = 0$,} \\
\cosh |\overset\frown{pr}| = \cosh |\overset\frown{pq}|\cdot\cosh |\overset\frown{qr}| & \text{if $K = - 1$.}
\end{cases} \]
Thus, it is not without reason to call \eqref{Eq:GPF} a generalized Pythagorean formula.

Moreover, in the case $K \neq 0$, $\rhotilde = - (1 / K)\log(1 - K\rho)$ is also a contrast function inducing the statistical structure $(g, \nabla)$ and for the three points $p, q, r$ as in Theorem $\ref{Th:GeneralizedPythagoreanFormula}$, we have
\[ \rhotilde(p, r) = \rhotilde(p, q) + \rhotilde(q, r), \]
which is just the same form as the Pythagorean formula for the canonical divergences.
This kind of divergences and the Pythagorean formula with its application to the theory of optimal transport are studied in Wong \cite{Wong2018}.
\smallskip

For the geometric divergences of $1$-conformally flat statistical manifolds, not necessarily of constant curvature, we have the following proposition.

\begin{proposition} \label{Prop:StarOrthogonalProjAndGeomDiv}
Suppose that $(\M, g, \nabla)$ is a simply connected $1$-conformally flat statistical manifold with the geometric divergence $\rho$.
For a $\nablastar$-geodesic $\gammastar : [0, t_0) \to \M$ with $\gammastar(0) = q$, $(X, 0)\rho(\cdot, \gammastar(t)) = 0$ holds for an arbitrary $X \in T_q(\M)$ satisfying $g(\dot\gammastar(0), X) = 0$ and  $t \in [0, t_0)$.
\end{proposition}

As an easy consequence of this proposition, we have a Gauss' lemma-like result:

\begin{corollary} \label{Cor:GaussLemmaType}
The $(\M, g, \nabla)$ and $\rho$ are as in Proposition \ref{Prop:StarOrthogonalProjAndGeomDiv}.
For $q \in \M$, there exists a positive real number $c_0$ such that for any $c \in (0, c_0)$ the level set $\{p \in \M;\ \rho(p, q) = c\}$ is orthogonal to any $\nablastar$-geodesic emanating from $q$.
\end{corollary}

The proposition and the corollary above are shown in \cite{Kurose2022}.

%% file: Kurose-Matsuzoe5.tex

\subsection{Affine Distributions}
\label{sec:5.1}

An $\R^{n + 1}$-valued one-form $\omega$ on $\M$ is called an \textit{affine distribution} (of codimension one) if at any point $p \in \M$, $\Ker\omega_p = \{0\}$, or equivalently $\omega_p : T_p\M \to \R^{n + 1}$ is injective.
When an immersion $f : \M \to \R^{n + 1}$ is given, we have an affine distribution $\omega$ by putting $\omega(X) = f_*X$ for any tangent vector $X$ on $\M$, however, not all affine distributions can be obtained in this way (see Remark \ref{Rem:ClosedAffineDistribution} below).

For a given affine distribution $\omega$, a map $\xi : \M \to \R^{n + 1}$ is said to be \textit{transversal to $\omega$} if $\R^{n + 1}$ is decomposed as
\begin{equation*}
\R^{n + 1} = \Image\omega_p \oplus \R\cdot\xi(p), \quad p \in \M.
\end{equation*}
As in the case of affine immersions of codimension one, using this decomposition we obtain an affine connection $\nabla$, a $(0, 2)$-tensor field $g$, a $(1, 1)$-tensor field $S$ and a one-form $\tau$ on $\M$ by
\begin{align*}
X\omega(Y) & = \omega(\nabla_XY) + g(X, Y)\xi, \\
X\xi & = - \omega(S(X)) + \tau(X)\xi.
\end{align*}
They are called, respectively, the induced connection, the affine fundamental form, the affine shape operator and the transversal connection form of the pair $(\omega, \xi)$.

We note that the exterior derivative of $\omega$ is given by
\begin{align}
d\omega(X, Y) & \equiv X\omega(Y) - Y\omega(X) - \omega([X, Y]) \notag \\
\label{Eq:d-omega}
& = \omega(T(X, Y)) + (g(X, Y) - g(Y, X))\xi,
\end{align}
where $T$ is the torsion tensor for $\nabla$.
In particular, we know that $g$ is symmetric if and only if $\Image (d\omega)_p \subset \Image \omega_p$, $p \in \M$ holds.
Hence whether $g$ is symmetric or not depends only on $\omega$, not on the choice of $\xi$.

\begin{remark} \label{Rem:ClosedAffineDistribution}
It follows from Equation \eqref{Eq:d-omega} that $\nabla$ is torsion-free and $g$ is symmetric if and only if $d\omega = 0$.
In this case, on any  simply connected domain $U$ in $\M$, there exists an $\R^{n + 1}$-valued function $f$ such that $df = \omega$.
By regarding $f$ as a map from $U$ to $\R^{n + 1}$, this implies that $f_*X = Xf = df(X) = \omega(X)$, $X \in TU$ and that the quantities $\nabla$, $g$, $S$ and $\tau$ above are just those for the pair $(f, \xi)$.
\end{remark}

To consider the influence of the choice of a transversal vector field more precisely, let $\xitilde$ be another transversal map to $\omega$.
Then there exist $V \in \VF$, $\phi \in \FCT$ and $\epsilon \in \{\pm 1\}$ such that
\begin{equation} \label{Eq:xitilde2}
\xitilde = \omega(V) + \epsilon e^\phi\xi.
\end{equation}
For the pair $(\omega, \xitilde)$, the corresponding quantities $\nablatilde, \gtilde, \Stilde, \tautilde$ are given by
\begin{gather}
\label{Eq:ADgtilde}
\gtilde(X, Y) = \epsilon e^{- \phi}g(X, Y), \\
\label{Eq:ADnablatilde}
\nablatilde_XY = \nabla_XY - \epsilon e^{- \phi}g(X, Y)V, \\
\label{Eq:ADStilde}
\Stilde(X) = \epsilon e^\phi S(X) - \nabla_XV + (\epsilon e^{- \phi}g(X, V) + X\phi + \tau(X))V, \\
\label{Eq:ADtautilde}
\tautilde(X) = \tau(X) + \epsilon e^{- \phi}g(X, V) + X\phi.
\end{gather}
Equation \eqref{Eq:ADgtilde} implies that whether $g$ is a definite symmetric tensor or not is independent of the choice of a transversal map; hence we can say that $\omega$ is \textit{(strictly) convex} if $g$ is symmetric and definite.
For such $\omega$, we always choose $\xi$ so that $g$ is positive definite.

\begin{definition}
A transversal vector field $\xi$ of $\omega$ is said to be \textit{equiaffine} if the transversal connection form $\tau$ vanishes identically.
\end{definition}

\begin{proposition}
When $\omega$ is convex, we can take an equiaffine transversal vector field $\xi$.
Moreover, if $\xitilde$ is another equiaffine transversal vector field, there exists $\phi \in \FCT$ such that
\[ \xitilde = e^\phi(- \omega(\grad_g\phi) + \xi). \]
\end{proposition}

From now on, we assume that $\omega$ is convex and $\xi$ is equiaffine, and we call such a pair $(\omega, \xi)$ an \textit{equiaffine distribution}.
Then, the identities $X(Y\omega(Z)) - Y(X\omega(Z)) - [X, Y]\omega(Z) = 0$ and $XY\xi - YX\xi - [X, Y]\xi = 0$ for $X, Y, Z \in \VF$ imply the following four formulas:
\begin{gather}
\label{Eq:ADGauss}
R(X, Y)Z = g(Y, Z)S(X) - g(X, Z)S(Y), \\
\label{Eq:ADCodazzi1}
(\nabla_Xg)(Y, Z) - (\nabla_Yg)(X, Z) = - g(T(X, Y), Z), \\
\label{Eq:ADCodazzi2}
(\nabla_XS)(Y) - (\nabla_YS)(S) = - S(T(X, Y)), \\
\label{Eq:ADWeingarten}
g(X, S(Y)) = g(Y, S(X)).
\end{gather}
Note that \eqref{Eq:ADCodazzi1} means that $(\M, g, \nabla)$ is a statistical manifold if and only if $\nabla$ is torsion-free, or equivalently, the pair $(\omega, \xi)$ is derived from an equiaffine immersion $(f, \xi)$.
However, even the case that torsion remains, such a structure $(g, \nabla)$ has its own significance (see Section \ref{sec:5.4}).

\begin{definition}
A pair $(g, \nabla)$ of a Riemannian metric $g$ and an affine connection $\nabla$ on $\M$ is called a \textit{statistical structure admitting torsion} on $\M$ if equation \eqref{Eq:ADCodazzi1} holds.
In this case, the triplet $(\M, g, \nabla)$ is called a \textit{statistical manifold admitting torsion}.
\end{definition}

\begin{proposition}
For a Riemannian metric $g$ and an affine connection $\nabla$ on $M$, $(g, \nabla)$ is a statistical structure admitting torsion if and only if the dual connection $\nabla^*$ of $\nabla$ with respect to $g$ is torsion-free.
\end{proposition}
Hence, from the point of view of the dual connection a statistical structure admitting torsion is a mere pair of a Riemannian metric and a torsion-free affine connection.

\begin{definition}
The \textit{conormal map} of an equiaffine distribution $(\omega, \xi)$ is a map $\CM : \M \to \dualsp{n + 1}$ satisfying at each point $p \in \M$,
\begin{equation*} \label{Eq:DefOfConormalMap}
\pairing{\CM(p)}{\omega(X)} = 0 \quad\text{for $X \in T_p\M$, and} \quad \pairing{\CM(p)}{\xi(p)} = 1.
\end{equation*}
\end{definition}

Following the discussion in affine immersions of codimension one, we have similar results on an equiaffine distribution and its conormal map.


\begin{proposition}
Suppose that $(g, \nabla)$ is a statistical structure admitting torsion on a simply connected manifold $\M$ of dimension $n \geq 2$.
Then, there exists an equiaffine distribution $(\omega, \xi)$ which induces $(g, \nabla)$ if and only if 
the dual connection $\nabla^*$ is 
projectively flat.

Moreover, if both $(\omega, \xi)$ and $(\omegatilde, \xitilde)$ are such two equiaffine distributions, there exists a non-singular matrix $A$ of order $n + 1$ such that 
$\omegatilde = A\omega$ and $\xitilde = A\xi$.
\end{proposition}

\begin{remark}
The condition `$\nabla^*$ is 
projectively flat' holds if and only if 
\begin{gather}
\label{Eq:ProjCurv1}
R^*(X, Y)Z = \frac{1}{n - 1}(\Ric^*(Y, Z)X - \Ric^*(X, Z)Y), \\
\label{Eq:ProjCurv2}
(\nabla^*_X\Ric^*)(Y, Z) = (\nabla^*_Y\Ric^*)(X, Z)
\end{gather}
holds for arbitrary $X, Y, Z \in \VF$.
We note that \eqref{Eq:ProjCurv1} identically holds when $n = 2$ and that \eqref{Eq:ProjCurv1} implies \eqref{Eq:ProjCurv2} when $n \geq 3$.
\end{remark}

When an equiaffine distribution $(\omega, \xi)$ of $\M$ induces a statistical structure admitting torsion $(g, \nabla)$, we say that \textit{the statistical manifold admitting torsion $(\M, g, \nabla)$ is realized by $(\omega, \xi)$}.

\subsection{Precontrast functions}
\label{sec:5.2}

Let $\delta$ be a function on $T\M \times \M$ satisfying that for each $q \in \M$, $\delta_q = \delta(\cdot, q) : T\M \to \R$ is a one-form on $\M$.
Then, for a given $X \in \VF$, we have a function $(p, q) \mapsto \rho(X_p, q)$ on $\M \times \M$, and for $X_1, \dots, X_i, X, Y_1, \dots, Y_j \in \VF$, we put
\begin{multline*}
\delta[X_1\dots X_iX|Y_1\dots Y_j](p) \\
= ((X_1, 0)\dots(X_i, 0)(0, Y_1)\dots(0, Y_j)\rho(X, \cdot))(p, p), \quad p \in \M.
\end{multline*}

\begin{proposition}
For $X_1, \dots, X_i, X, Y_1, \dots, Y_j, Z, W \in \VF$ ($i, j \geq 0$) and $\phi \in \FCT$, we have
\begin{enumerate}
\item $\delta[X_1\dots X_iX|Y_1\dots Y_j]$ is $\R$-linear in $X_1, \dots, X_i, X, Y_1, \dots, Y_j$;
\item $\begin{aligned}[t] & \delta[(\phi X_1)X_2\cdots X_iX|Y_1\cdots Y_j] \\ & \qquad = \delta[X_1\cdots X_iX|(\phi Y_1)Y_2\cdots Y_j] = \phi\delta[X_1\cdots X_iX|Y_1\cdots Y_j]; \end{aligned}$
\item $\begin{aligned}[t] & Z\delta[X_1\cdots X_iX|Y_1\cdots Y_j] \\ & \qquad = \delta[ZX_1\cdots X_iX|Y_1\cdots Y_j] + \delta[X_1\cdots X_iX|ZY_1\cdots Y_j]; \end{aligned}$
\item $\begin{aligned}[t] & \delta[[Z, W]X_1\cdots X_iX|Y_1\cdots Y_j] \\ & \qquad = \delta[ZWX_1\cdots X_iX|Y_1\cdots Y_j] - \delta[WZX_1\cdots X_iX|Y_1\cdots Y_j]. \end{aligned}$
\end{enumerate}
\end{proposition}

\begin{corollary}
If $\delta[X|\,] = 0$ for any $X \in \VF$, then $\delta[XY|\,] = - \delta[X|Y]$ holds and
\begin{equation} \label{Eq:gIndByPrecontrastFct}
g(X, Y) = - \delta[X|Y],
\end{equation}
defines a $(0, 2)$-tensor field $g$ on $\M$.
\end{corollary}

\begin{definition}
The function $\delta$ on $T\M \times \M$ is called a \textit{precontrast function} of $\M$ if the following two conditions are satisfied:
\begin{enumerate}
\item $\delta[X|\,] = 0$ for an arbitrary vector field $X$ on $\M$;
\item The tensor field $g$ defined by 
\eqref{Eq:gIndByPrecontrastFct} is non-degenerate.
\end{enumerate}
Moreover, a precontrast function $\delta$ is said to be \textit{convex} if $g$ provides a Riemannian metric on $M$.
\end{definition}

If a convex precontrast function $\delta$ satisfies that $d\delta_q = 0$ for an arbitrary point $q \in \M$, 
then there locally exists a contrast function $\rho$ such that $\delta(X, \cdot) = (X, 0)\rho$, $X \in \VF$; hence, convex precontrast functions may be referred to as \textit{contrast funcitons in differential form}.

As a contrast function induces a statistical structure, a convex precontrast function induces a statistical structure admitting torsion on $\M$:

\begin{proposition} \label{Prop:SSATIndByPrecontrastFct}
Let $\delta$ be a convex precontrast function on $\M$ and $g$ the Riemannian metric induced by \eqref{Eq:gIndByPrecontrastFct}.
Then, we have two affine connections $\nabla$ and $\nablastar$ on $\M$ by
\begin{equation*} \label{Eq:nablaIndByPrecontrastFct}
g(Z, \nabla_XY) = - \rho[XY|Z] \quad\text{and}\quad g(\nablastar_XZ, Y) = - \rho[Y|XZ].
\end{equation*}
Moreover, the pair $(g, \nabla)$ is a statistical structure admitting torsion on $\M$ and $\nablastar$ is the dual connection of $\nabla$ with respect to $g$.
\end{proposition}

\begin{remark}
Let $\delta$ be a convex precontrast function on $\M$ inducing a statistical structure admitting torsion $(g, \nabla)$.
For a function $\phi$ on $\M$, a map $\deltatilde$ defined by
\begin{equation*}
\deltatilde(X, q) = e^{\phi(q)}\delta(X, q) \quad (X \in \VF, q \in \M)
\end{equation*}
is also a convex precontrast function and induces a statistical structure admitting torsion $(\gtilde, \nablatilde)$ which satisfies Equations \eqref{Eq:AlphaConfDeform1} and \eqref{Eq:AlphaConfDeform2} with $\alpha = 1$.
\end{remark}

\subsection{Geometric Predivergence of Statistical Manifolds Admitting Torsion Realized by Equiaffine Distributions}
\label{sec:5.3}

We suppose that $(\M, g, \nabla)$ is a statistical manifold admitting torsion realized by an equiaffine distribution $(\omega, \xi)$ with the conormal map $\CM$.
We define the \textit{geometric predivergence} (or \textit{geometric divergence in differential form}) $\delta$ of $(\M, g, \nabla)$ by
\begin{equation*}
\delta(X, q) = \pairing{\CM(q)}{\omega(X)} \quad (X \in \VF, q \in \M).
\end{equation*}
It can be easily checked that the change $(\omega, \xi) \mapsto (A\omega, A\xi)$ by any non-singular matrix $A$ of order $n + 1$ leaves $\delta$ invariant, thus the predivergence is determined uniquely for $(\M, g, \nabla)$.

\begin{proposition}
The predivergence of $(\M, g, \nabla)$ is a convex precontrast function which induces $(g, \nabla)$ on $\M$.
\end{proposition}

For predivergences, it may not be easy to obtain quantitative results like the generalized Pythagorean formula, however, as we see below, we have several qualitative ones.

\begin{proposition} \label{Prop:Predivergence1}
Let $\delta$ be the predivergence of $(\M, g, \nabla)$ and $\gamma : [0, t_0) \to \M$ a $\nablastar$-geodesic emanating from $\gamma(0) = p$.
Then, for any $X \in T_p\M$ satisfying $g(\dot\gamma(0), X) = 0$, $\delta(X, \gamma(t)) = 0$ holds for all $t \in [0, t_0)$.
\end{proposition}

\begin{corollary}
Let $(\M, g, \nabla)$ and $\delta$ be as in Proposition \ref{Prop:Predivergence1}.
For an arbitrary point $p \in \M$ and a tangent vector $X \in T_p\M$, there exist a neighborhood $\mathcal{U}$ of $p$ in $\M$ such that for $q \in \mathcal{U}$, $\delta(X, q) = 0$ holds if and only if there exists a $\nablastar$-geodesic which joins $p$ and $q$ and is orthogonal to $X$ at $q$.
\end{corollary}

We give one more qualitative result.
Let $\N$ be a $\nabla$-autoparallel regular submanifold of $\M$.
Then, we have an affine connection $\nabla|_\N$ on $\N$ by $(\nabla|_\N)_XY = \nabla_XY$, $X, Y \in \mathfrak{X}(\N)$.
We denote by $g^\N$ the metric on $\N$ induced from $g$ and by $(\nabla|_\N)^*$ the dual connection of $\nabla|_\N$ with respect to $g^\N$.
In this situation, we have the following theorem.

\begin{theorem} \label{Th:ThreePerpendiculars}
Let $p$ be a point of $\N$ and $X$ a tangent vector of $\N$ at $p$.
In a sufficient small neighborhood $\mathcal{U}$ of $p$ in $\M$, if a point $q \in \N \cap \mathcal{U}$ can be joined with $p$ by a $(\nabla|_\N)^*$-geodesic which is orthogonal to $X$ at $p$ and if a point $r \in \mathcal{U}$ can be joined with $q$ by a $\nablastar$-geodesic which is orthogonal to $\N$ at $q$, then the points $r$ and $p$ can be joined by a $\nablastar$-geodesic which is orthogonal to $X$ at $p$.
\end{theorem}
This result can be regarded as a generalization of `the theorem of three perpendiculars' in the Euclidean solid geometry.

%
%
%

\subsection{Examples}
\label{sec:5.4}

We give two examples of equiaffine distributions, which we find in quantum information geometry (cf.\ \cite{AN2000}).

We denote by $\Herm{d}$ the space of all Hermitian matrices of order $d$.
Let $\S$ be a subset of $\Herm{d}$ defined by
\[ \S = \{P \in \Herm{d};\ P > 0,\, \trace P = 1\}, \]
where `$P > 0$' means that $P$ is positive definite.
At each point of $\S$, the tangent space of $\S$ is naturally identified with
\[ \calA_0 = \{X \in \Herm{d};\ \trace X = 0\}. \]
For an element of $\calA_0$, say $X$, we indicate the corresponding vector field $\S \ni P \mapsto X$ by $\Xtilde$.

The first example of equiaffine distributions is as follows:
for $X \in \calA_0$ and $P \in \S$, we set $\omegaS_P(\Xtilde) \in \Herm{d}$, called the \textit{symmetric logarithmic derivative} (SLD) of $P$ in the direction $X$, 
as a solution $L \in \Herm{d}$ of the equation
\[ \frac{1}{2}(PL + LP) = X, \quad X \in \calA_0, P \in \S. \]
It is known that this equation has a unique solution for each $X$ and $P$, hence we obtain a $\Herm{d}$-valued one-form $\omegaS$ on $\S$.

Moreover, setting the map $\xi : \S \to \Herm{d}$ by $\xi(P) = - I_d$, $P \in \S$, we obtain an equiaffine distribution $(\omegaS, \xi)$.
The statistical structure admitting torsion $(\gS, \nablaS)$ induced by $(\omegaS, \xi)$ is:
\begin{gather*}
\gS_P(\Xtilde, \Ytilde) = \frac{1}{2}\trace\left[P\left(\omegaS(\Xtilde)\omegaS(\Ytilde) + \omegaS(\Ytilde)\omegaS(\Xtilde)\right)\right], \\
\left(\nablaS_{\Xtilde}\Ytilde\right)_P = \gS_P(\Xtilde, \Ytilde)P - \frac{1}{2}\left(X\omegaS_P(\Ytilde) + \omegaS_P(\Ytilde)X\right).
\end{gather*}
The predivergence is given by
\[ \deltaS(\Xtilde_P, Q) = - \trace(Q\omegaS_P(\Xtilde)), \quad X \in \calA_0,\, P, Q \in \S. \]

Next we define another $\Herm{d}$-valued one-form $\omegaR$ on $\S$ by
\[ \omegaR_P(\Xtilde) = \frac{1}{2}(P^{- 1}X + XP^{- 1}), \quad X \in \calA_0, P \in \S. \]
Then the pair of $\omegaR$ and the map $\xi = - I_d$ same as above is also an equiaffine distribution.
Its induced statistical structure admitting torsion $(\gR, \nablaR)$ is:
\begin{gather*}
\gR_P(\Xtilde, \Ytilde) = \frac{1}{2}\trace\left[P^{- 1}\left(XY + YX\right)\right], \\
\omegaR_P\left(\nablaR_{\Xtilde}\Ytilde\right) = \gR_P(\Xtilde, \Ytilde)I_d - \frac{1}{2}\left(P^{- 1}XP^{- 1}Y + YP^{- 1}XP^{- 1}\right).
\end{gather*}
The predivergence for $(\gR, \nablaR)$ is expressed as
\[ \deltaR(\Xtilde_P, Q) = - \frac{1}{2}\trace\left[(QP^{- 1} + P^{- 1}Q)X\right], \quad X \in \calA_0,\, P, Q \in \S. \]

\begin{remark}
The Riemannian metrics $\gS$ and $\gR$ are called the \textit{SLD metric} and \textit{real RLD metric}, respectively, in quantum information geometry, and they play a very important role in the theory of quantum estimation.
\end{remark}

\begin{remark}
Both the affine connections $\nablaS$ and $\nablaR$ are curvature-free, and hence their dual connections are flat.
In fact, $(\nablaS)^* = (\nablaR)^*$ is the restriction of the standard flat connection of $\Herm{d}$ to $\S$.
\end{remark}